\documentclass[11pt]{amsart}
\usepackage{amssymb}
\usepackage[hidelinks]{hyperref}
\newtheorem{thm}{Theorem}[section]
\newtheorem{prop}[thm]{Proposition}

\newtheorem{cor}[thm]{Corollary}
\newtheorem{lem}[thm]{Lemma}
\theoremstyle{definition}
\newtheorem{prob}[thm]{Problem}
\newtheorem{ques}[thm]{Question}
\def\F{\mathbb F}
\def\L{\mathcal L}
\DeclareMathOperator{\dv}{div}
\DeclareMathOperator{\ev}{ev}
\DeclareMathOperator{\wt}{wt}
\title[Rank Bounds for Minimum-Weight Parity Checks]{Rank Bounds for Minimum-Weight Parity Checks of One-Point Hermitian Codes}
\author{Rahim Rahmati-Asghar}
\address{Department of Mathematics, Faculty of Basic Sciences,\newline University of Maragheh, P.O. Box 55181-83111, Maragheh, Iran}
\email{rahmatiasghar.r@maragheh.ac.ir}

\begin{document}
\begin{abstract}
We study sparse parity-check realizations of a prescribed algebraic geometry evaluation code. We distinguish the existence of short checks, generation of the full dual by short checks, and selection of a basis with bounded coordinate participation. For the one-point Hermitian code \(C_L(D,d(s+1)P_\infty)\), with \(1\le d<s\), we use the known classification of minimum-weight dual supports to study checks from selected affine directions. With \(t\) directions, the common kernel exceeds the prescribed code in dimension by at least \(\sum_{r=1}^{s-d}\max\{d+1-r(t-1),0\}\) for \(t\ge1\). For all \(1\le d<s\), we construct relations between the checks from distinct parallel classes and derive rank bounds that distinguish collections with and without the vertical direction. For one vertical and one nonvertical direction at $d=s-2$, we prove the exact rank formula $2(s^2-s)+s^2-2(s-1)$. If the checks from \(t\) directions span the dual, consecutive blocks along each line yield a parity-check matrix of maximum row weight \(d+2\) and maximum column weight at most \(t(d+2)\); whether such a spanning collection exists is open in general. For \(d=1\), we prove that no triple containing the vertical direction spans the dual, and exact computations over six fields show that every nonvertical triple spans in those cases.
\end{abstract}
\maketitle

\section{Introduction}

An algebraic geometry evaluation code is specified by a curve, a divisor, and a set of evaluation points. Its parity-check matrix can vary while these data are fixed. A row of small Hamming weight gives an equation involving few coordinates. A small column weight limits the number of equations in which an individual coordinate participates. When both weights are bounded, the associated Tanner graph has bounded degrees on both sides, and a full syndrome can be computed with a number of field operations linear in the code length. Uniformly bounded row and column weights place a family in the low-density parity-check regime. The bounds below are uniform in the fixed-parameter regime where $d$ and $t$ remain bounded as the field size grows; in that regime the dimension $k_d=\binom{d+2}{2}$ is fixed and the rate tends to zero. The paper does not establish asymptotically good LDPC families; it characterizes the rank of short checks and the structure of conditional sparse realizations within this setting. In a related decoding setting, Chen uses bit-reliability-dependent adaptation of a binary parity-check matrix for a Hermitian code in an iterative soft-decision decoder \cite{Chen}. Our bounds concern fixed matrices over the code alphabet. Decoder performance depends on additional properties of the matrix and is outside the scope of these bounds.

The dual minimum distance determines the smallest support of a nonzero check. For a sparse realization, the short checks must collectively impose all the constraints defining the code. Even when a short check passes through every coordinate, the common kernel of the short checks may strictly contain the prescribed code. A further question arises when the short checks span the dual. Selecting independent checks may concentrate their supports at particular coordinates.

The classification of individual minimum-weight dual supports is known for the Hermitian codes studied here \cite{BR,Ravagnani}. The present work addresses a different question: the collective rank of all short checks supported on lines in selected directions, and whether these checks span the full dual. This asks when restrictions of degree at most $d$ on selected parallel classes force a single polynomial of total degree at most $d$ on the evaluation set. We prove a quantitative rank deficit for small collections of directions, an exact rank formula for one vertical and one nonvertical direction at $d=s-2$, and a conditional sparse realization from a spanning collection. Standard AG duality describes parity checks by residues \cite{CR}. Curve-based locally recoverable codes use fibers or line sections to give local interpolation rules \cite{BTV,HermitianLift,MMMurphy}.

\section{The sparse realization problem}

Let \(X/\F_q\) be a smooth, projective, geometrically irreducible curve of genus \(g\), let \(D=P_1+\cdots+P_n\) be a sum of distinct rational points, and let \(G\) be an \(\F_q\)-rational divisor disjoint from \(D\). Write \(\ell(A)=\dim_{\F_q}\L(A)\), where \(\L(A)=\{0\}\cup\{f\in\F_q(X)^\times:\dv(f)+A\ge0\}\). Set
\[
 C=C_L(D,G)=\ev_D\L(G),\qquad k=\ell(G)-\ell(G-D).
\]
We assume \(k<n\) and use the Euclidean dual \(C^\perp\). For a matrix \(H\), let \(\mathrm{rowwt}(H)\) and \(\mathrm{colwt}(H)\) denote its maximum row and column weights.

\begin{prob}[Sparse parity-check realization]
Given \((X,D,G)\) and positive integers \(w_r,w_c\), determine whether there is a matrix \(H\) over \(\F_q\) with
\[
 \ker H=C_L(D,G),\qquad
 \mathrm{rowwt}(H)\le w_r,\qquad
 \mathrm{colwt}(H)\le w_c.
\]
Determine how the geometry of \((X,D,G)\) controls the feasible pairs \((w_r,w_c)\).
\end{prob}

A short check at threshold \(w\) is a nonzero dual word of weight at most \(w\). A coordinate participates in a check if its entry in that check is nonzero. Bounded coordinate participation means that each coordinate participates in at most \(w_c\) of the chosen checks. For \(w\ge1\), put
\[
 V_w(C)=\operatorname{span}_{\F_q}\{h\in C^\perp:\wt(h)\le w\}.
\]
The row bound alone is feasible exactly when \(\dim V_w(C)=n-k\). The joint bounds are feasible exactly when \(C^\perp\) has a basis of weight-\(\le w_r\) words whose supports contain each coordinate at most \(w_c\) times. Indeed, any check matrix with kernel \(C\) has row space \(C^\perp\), and deleting dependent rows cannot increase either weight.

\begin{prop}
For a subdivisor \(0\le S\le D\), let \(C^\perp[S]\) be the space of dual words supported on \(S\). Then
\[
 \dim C^\perp[S]=\deg S-\ell(G)+\ell(G-S),
 \qquad
 V_w(C)=\sum_{\substack{0\le S\le D\\\deg S\le w}} C^\perp[S].
\]
\end{prop}
\begin{proof}
The map evaluating \(\L(G)\) at the points of \(S\) has kernel \(\L(G-S)\). Its image has annihilator \(C^\perp[S]\) under the identification by extension by zero. The formula follows from rank--nullity. Each word of weight at most \(w\) belongs to the summand indexed by its support, and every word in such a summand has weight at most \(w\).
\end{proof}

The formula determines the dimensions of individual summands. Computing the dimension of their sum requires controlling relations among checks on different supports. If \(d^\perp=d(C^\perp)\), every feasible pair satisfies
\[
 w_r\ge d^\perp,\qquad nw_c\ge(n-k)d^\perp,\qquad
 d^\perp\ge \deg G-2g+2.
\]
The first two inequalities follow by counting nonzero entries in a parity basis. The third is the standard designed-distance bound for the differential dual \cite{CR}. Indeed, a nonzero residue check supported on \(S\) has a differential representative whose divisor is at least \(G-S\). At each point of \(D-S\) its residue vanishes and the differential has at most a simple pole there, so it is regular there. Taking degrees gives \(2g-2\ge \deg G-\deg S\). In particular, a family with redundancy proportional to length and with \(\deg G-2g+2\) growing linearly in length cannot have uniformly bounded row or column weights.

\section{Direction bounds for one-point Hermitian codes}

Let \(s\ge2\) be a prime power, let \(K=\F_{s^2}\), and let \(D\) consist of the \(s^3\) affine rational points of \(y^s+y=x^{s+1}\). For \(1\le d<s\), set
\[
 C_d=C_L(D,d(s+1)P_\infty).
\]
By a \emph{direction} in the affine plane $\mathbb A^2(K)=K^2$ we mean a $1$-dimensional $K$-subspace of $K^2$, that is, a point of the projective line $\mathbb P^1(K)$. The \emph{vertical direction} is the subspace $K\cdot(0,1)$, whose affine translates are the vertical lines $x=c$. Every other direction is uniquely determined by a \emph{slope} $a\in K$ and equals $K\cdot(1,a)$, whose affine translates are the lines $y=ax+b$. An affine line has direction $\delta$ if it is a translate of the one-dimensional subspace $\delta$. Each direction $\delta$ is the kernel of a nonzero homogeneous linear form $\ell$; the level sets of $\ell$ are precisely the lines of direction $\delta$, and $\ell$ is constant on each. The notion ``direction'' is the standard notion of a ``parallel class'' of lines in the affine plane; see \cite[Chapter~1]{Hirschfeld} for the finite-geometric background, and 
\cite{ACG} for the terminology of parallel classes applied to the Hermitian 
curve. The use of ``slope'' for a nonvertical direction follows the 
Hermitian-lifted-code literature \cite{HermitianLift,MMMurphy}.

The Hermitian monomial basis \cite[Section 2]{BR}, with pole orders \(s\) and \(s+1\) for \(x\) and \(y\), identifies \(C_d\) with evaluation of all polynomials of total degree at most \(d\). In fact, the next total degree has minimum pole order \((d+1)s>d(s+1)\). Evaluation is injective in this range, so \(k_d=\binom{d+2}{2}\). This is the code \(C(d,0)\) of Ballico and Ravagnani. Their minimum-weight classification \cite[Theorem 17(1) in the arXiv version]{BR} gives \(d(C_d^\perp)=d+2\) and identifies the minimum supports as the collinear sets of \(d+2\) affine points.

For a set \(\mathcal T\) of directions, let \(W_{\mathcal T}\) be the span of all minimum-weight checks whose supporting lines have directions in \(\mathcal T\). On a line with \(m\) evaluation points, the local code (the common kernel of the local checks on that line) is the evaluation of univariate polynomials of degree at most \(d\); the local check space is its dual. To see this when \(m>d+1\), fix \(d+1\) points and impose the unique check on those points and each remaining point. The equations force the interpolating polynomial on the first \(d+1\) points to give all remaining values. For \(m\le d+1\), every assignment interpolates. Thus \(W_{\mathcal T}^{\perp}\) is a code defined by low-degree restrictions on the selected lines, as in the curve-lifting framework of \cite[Definition 3.2]{MMMurphy}. The question here is when this space equals the prescribed full code \(C_d\).

\begin{thm}[Rank deficit for selected directions]
\label{thm:direction-deficit}
For \(t=|\mathcal T|\ge1\),
\[
 \dim_K(W_{\mathcal T}^{\perp}/C_d)
 \ge \sum_{r=1}^{s-d}\max\{d+1-r(t-1),0\}.
\]
\end{thm}
\begin{proof}
For each direction choose a nonzero homogeneous linear form \(\ell_i\) constant along its lines, and put \(L=\prod_i\ell_i\), a homogeneous form of degree $t$. For $1\le r\le s-d$, let $H_r$ be the space of homogeneous binary forms of degree $d+r-rt$, with $H_r=0$ when this degree is negative. The space $L^rH_r$ consists of homogeneous polynomials of total degree $d+r$ and has dimension
\[
 \dim H_r=\max\{d+1-r(t-1),0\}.
\]

\emph{Restriction to a selected line.} On a line of direction $i$, the factor $\ell_i$ is constant; hence $L^r$ restricts to a form of degree at most $r(t-1)$ (or to zero). Multiplying by $H_r$ gives a restriction of degree at most $r(t-1)+d+r-rt=d$. Thus every element of $L^rH_r$ evaluates on $D$ to a word orthogonal to every local check on every selected line, that is, an element of $W_{\mathcal T}^\perp$.

\emph{Injectivity.} A monomial $x^iy^j$ of total degree $m=i+j$ has pole order $is+j(s+1)=ms+j$ at $P_\infty$. For fixed $m$, the integers $ms+j$ with $0\le j\le m$ are distinct and lie in the interval $[ms,ms+m]$. For $m<s$, one has $ms+m<(m+1)s$, so the intervals $[ms,ms+m]$ for $0\le m\le s$ are pairwise disjoint. Hence the integers $ms+j$ with $0\le m\le s$ and $0\le j\le m$ are all distinct, and all lie in $[0,s(s+1)]$ with $s(s+1)<s^3$. A polynomial of total degree $\le s$ that vanishes on all $s^3$ points of $D$ has at least $s^3$ zeros and at most $s(s+1)<s^3$ poles at $P_\infty$, so its divisor has positive degree, a contradiction unless it is zero. Thus evaluation is injective on polynomials of total degree $\le s$.

\emph{Independence modulo $C_d$.} Suppose $\sum_r f_r\in C_d$ with $f_r\in L^rH_r$. Then $\sum_r f_r=\ev_D(g)$ for some $g$ of total degree $\le d$, so $\sum_r f_r-g$ vanishes on $D$ and has total degree $\le s$. By injectivity it is zero as a polynomial. Since $f_r$ is homogeneous of degree $d+r\ge d+1$ and $g$ has degree $\le d$, the degree-$(d+r)$ homogeneous component of $\sum_r f_r-g$ is $f_r$, so each $f_r$ vanishes. Hence the spaces $L^rH_r$ for $1\le r\le s-d$ are independent modulo $C_d$.

Summing dimensions gives the bound. The $r=1$ summand has dimension $\max\{d+2-t,0\}$, which is positive for $t\le d+1$ and zero for $t\ge d+2$. The first term therefore excludes $1\le t\le d+1$, and the bound is strictly positive whenever $t\le d+1$.
\end{proof}

\begin{cor}[Necessary number of directions]
\label{cor:necessary-directions}
If the minimum-weight checks supported on lines in a set
$\mathcal T$ of directions generate $C_d^\perp$, then
$|\mathcal T|\ge d+2$.
\end{cor}
\begin{proof}
If $1\le t=|\mathcal T|\le d+1$, the $r=1$ summand in
Theorem~\ref{thm:direction-deficit} equals $d+2-t>0$.
Thus $W_{\mathcal T}^{\perp}$ properly contains $C_d$, so
$W_{\mathcal T}\ne C_d^\perp$.
\end{proof}

\begin{prop}[A count of available checks]
\label{prop:count-checks}
If \(t_{\mathrm{nv}}\) nonvertical directions and \(\epsilon\in\{0,1\}\) vertical directions generate \(C_d^\perp\), then
\[
 s^3-k_d \le t_{\mathrm{nv}}(s^2-s)(s-d)
                +\epsilon s^2(s-d-1).
\]
\end{prop}
\begin{proof}
For one direction the lines have disjoint evaluation sets, so the dimensions of their check spaces add. Each vertical line has \(s\) affine points. Each nonvertical line has either one or \(s+1\) affine points. Indeed, substituting \(y=ax+b\) gives \((x-a^s)^{s+1}=b^s+b+a^{s+1}\). Exactly \(s\) intercepts per slope make the right-hand side zero, and the remaining \(s^2-s\) intercepts give norm equations with \(s+1\) solutions. A line with \(m\) points contributes \(\max\{m-d-1,0\}\) independent checks. These are exact ranks for individual directions. Summing them gives the stated upper bound for their combined rank. The corresponding one-direction deficits are \(s^3-k_d-(s^2-s)(s-d)\) for a nonvertical direction and \(s^2(d+1)-k_d\) for the vertical direction.
\end{proof}

\begin{lem}[Quotient kernel]
\label{lem:quotient-kernel}
Let $E$ and $W$ be finite-dimensional vector spaces over $K$, let $V\subseteq W$ be a subspace, let $A:E\to W$ be linear, and let $\pi:W\to W/V$ be the quotient map. Then
\[
 \ker(\pi A)=A^{-1}(V),\qquad
 \dim\ker(\pi A)=\dim\ker A+\dim(\operatorname{im}A\cap V).
\]
\end{lem}
\begin{proof}
The equality $\ker(\pi A)=A^{-1}(V)$ is immediate. For the dimension formula, restrict $A$ to $A^{-1}(V)$: the kernel of the restriction is $\ker A$, and the image is $\operatorname{im}A\cap V$. Rank-nullity for the restriction gives the result.
\end{proof}

\begin{thm}[Relations between parallel classes]
\label{thm:endpoint-relations}
Put \(h=s-d\) and suppose \(\mathcal T\) consists of \(t\ge1\) nonvertical directions, possibly together with the vertical direction. If the vertical direction is absent, then
\[
 \dim_K W_{\mathcal T}
 \le t(s^2-s)h-\max\{th-h-1,0\}.
\]
If the vertical direction is present and \(h\ge2\), then
\[
 \dim_K W_{\mathcal T}
 \le t(s^2-s)h+s^2(h-1)-th-h(s-2).
\]
For \(h=1\) the vertical direction contributes no checks, and the space $W_{\mathcal T}$ coincides with the space for the same nonvertical directions with the vertical direction absent, so the first bound applies.
\end{thm}
\begin{proof}
\emph{Stage 1: nonvertical class sums.} On a nonvertical secant of slope \(a\), the abscissas are the roots of \(p(T)=(T-a^s)^{s+1}-c\), with \(c\in\F_s^\times\). The coefficient of \(T^s\) in the Lagrange interpolant of values \(u_x\) is \(\sum_x u_x/p'(x)\). Since \(c/p'(x)=x-a^s\), the vectors with entries \((x-a^s)^j\), \(1\le j\le h\), are checks: multiplying a degree-\(\le d\) polynomial by \((T-a^s)^{j-1}\) gives degree at most \(s-1\). These vectors are independent by the root bound, and their number equals the local check dimension.

For each slope \(a\) and exponent \(j\), sum the corresponding basis rows over its secants. Every point of \(D\) lies on exactly one line of slope \(a\). If that line is a secant, exactly one summand gives the coefficient \((x-a^s)^j\) there. If it is tangent, there is no summand and \(x=a^s\), so the same formula gives zero. Thus the sum is \(\ev_D((x-a^s)^j)\) on all of \(D\). Write $S_{a,j}$ for these formal sums. As elements of the coefficient space $E$ introduced below, the $S_{a,j}$ have pairwise disjoint supports (the $j$-th coordinates of the slope-$a$ secants), hence are independent in $E$. Their images lie in the space of evaluations of polynomials in \(x\) of degree at most \(h\), which has dimension \(h+1\). This gives
\[
 \dim_K W_{\mathcal T}\le t(s^2-s)h-\max\{th-(h+1),0\}
 = t(s^2-s)h-\max\{th-h-1,0\}.
\]
The correction $\max\{th-h-1,0\}$ is positive exactly when $h(t-1)>1$: it is positive for all \(t\ge2\) when \(h\ge2\), for \(t\ge3\) when \(h=1\), and zero otherwise. For \(t\ge2\), the images of the formal sums already span the entire space of polynomials in \(x\) of degree at most \(h\): each slope gives the hyperplane of polynomials vanishing at \(a^s\), and two distinct such hyperplanes sum to the whole space. This computes the rank on the space of class sums only.

\emph{Stage 2: inclusion in the vertical check space.} On a vertical fiber the monic root polynomial is \(T^s+T-x^{s+1}\), with derivative \(1\). The same interpolation identity gives the all-ones check on that fiber when \(d\le s-2\). This vector lies in the span of the minimum-weight checks on the fiber by the fixed-\((d+1)\)-point interpolation argument above, which generates the full local check space. The vertical fibers partition \(D\). Writing \(\mathbf 1_{x=b}\) for the indicator of the fiber at \(b\), every vector of values \(F(x)\) equals \(\sum_{b\in K}F(b)\mathbf 1_{x=b}\). Hence each nonvertical class sum belongs to the vertical direction space $V=W_{\mathrm{vert}}$.

\emph{Stage 3: additional norm-class relations.} Write $N=t(s^2-s)h$. Let $E=K^N$ have one formal basis vector for each nonvertical local basis row, and let $A:E\to K^{s^3}$ send each formal basis vector to that row. If \(\pi:K^{s^3}\to K^{s^3}/V\) is the quotient map, Lemma~\ref{lem:quotient-kernel} gives
\[
 \dim_K W_{\mathcal T}=\dim_K V+\operatorname{rank}(\pi A)
 =\dim_K V+N-\dim_K\ker(\pi A),
\]
and $\dim\ker(\pi A)=\dim\ker A+\dim(U\cap V)$ with $U=A(E)$. All \(th\) formal class sums lie in \(\ker(\pi A)\), and their independence is in \(E\). To obtain further independent elements of this quotient kernel, fix one selected slope \(a\). For each \(c\in\F_s^\times\) and \(1\le j\le h\), sum the \(j\)-th rows of that slope only over the secants with norm parameter \(c\). This gives the values of \((x-a^s)^j\) on the set where \((x-a^s)^{s+1}=c\), and zero elsewhere. These vectors depend only on \(x\). The hypothesis \(h\ge2\) ensures that the vertical fiber indicators belong to \(V\), so the corresponding formal sums again map to zero in the quotient. Their formal coefficient vectors have disjoint nonempty supports in \(E\) and span a space of dimension \(h(s-1)\). Its intersection with the space of the original \(th\) formal sums has dimension \(h\): an element of the intersection has zero coefficients on the rows of every other slope, and for the fixed slope the original sums run over all norm parameters. Consequently, these two subspaces together have dimension
\[
th+h(s-1)-h=th+h(s-2)
\]
inside $\ker(\pi A)$. Thus the quotient kernel has dimension at least \(th+h(s-2)\). The rank formula and \(\dim_K V=s^2(h-1)\) give the second inequality. If \(h=1\), each vertical fiber has too few points to support a minimum-weight check.
\end{proof}

\begin{prop}[Exact rank for a vertical and a nonvertical direction when \(d=s-2\)]
\label{prop:exact-rank}
For \(s\ge3\) and \(d=s-2\), the check space from the vertical direction and one nonvertical direction has rank
\[
 2(s^2-s)+s^2-2(s-1).
\]
\end{prop}
\begin{proof}
The affine substitution \((x,y)\mapsto(x-b,y-b^sx+c)\), where \(b^s\) is the given nonvertical slope and \(c^s+c=b^{s+1}\), preserves the curve and total degree and sends that slope to zero. Thus we use the horizontal direction. In this case \(h=2\), so the vertical check space consists exactly of vectors depending only on \(x\), since each vertical fiber contributes one independent all-ones check.

\emph{Direct sum over horizontal secants.} Distinct horizontal secants have disjoint evaluation sets, so the horizontal check space is the direct sum of the local check spaces on the individual secants. Each secant with at least $d+2$ points carries a two-dimensional local space.

For each \(c\in\F_s^\times\), the horizontal lines with intercept of trace \(c\) all have the same set of abscissas \(N_c=\{x:x^{s+1}=c\}\). By the preceding theorem, their local check space in these coordinates is spanned by \(x\) and \(x^2\). The horizontal checks vanish at the tangent points with \(x=0\). Hence a vector depending only on \(x\) belongs to the horizontal check space precisely when it vanishes at \(x=0\) and restricts on each \(N_c\) to a linear combination of \(x,x^2\). These two functions are independent on each \(N_c\) by the root bound, and the sets \(N_c\) are disjoint, so the intersection of the two direction spaces has dimension \(2(s-1)\). Subtracting that dimension from the sum of their ranks proves the formula.
\end{proof}

For \(s=3\) and \(d=1\), exact elimination over \(\F_9=\F_3[z]/(z^2+1)\) gives rank \(17\) for these two directions. The matrix has nine vertical fiber indicators and twelve horizontal rows, with coefficients \(x,x^2\) on each of the six horizontal secants. The proposition shows that the strengthened vertical bound is attained for every \(s\ge3\) when \(t=1\) and \(h=2\), including this example. For \(t\ge2\), the theorem gives an upper bound and its sharpness remains undetermined.

\begin{prop}[A bounded column weight from selected directions]
\label{prop:column-weight}
If \(W_{\mathcal T}=C_d^\perp\) for a set of \(t\) directions, then \(C_d\) has a parity-check matrix of maximum row weight \(d+2\) and maximum column weight at most \(t(d+2)\).
\end{prop}
\begin{proof}
Order the evaluation points on each selected line and use the checks on consecutive blocks of \(d+2\) points. Adjacent blocks share \(d+1\) distinct parameters, which force their degree-\(\le d\) interpolants to coincide. Thus the matrix has kernel \(W_{\mathcal T}^{\perp}=C_d\). A coordinate occurs in at most \(d+2\) blocks on one line and belongs to exactly one line per direction. Deleting dependent rows yields a parity basis with the same bounds.
\end{proof}

\emph{Conditional nature.} Proposition~\ref{prop:column-weight} is an implication, not an existence theorem: it requires a direction set whose minimum-weight checks span $C_d^\perp$. Whether such a set exists for given $(s,d)$ is open in general and is the content of the question below.

\begin{ques}
\label{ques:main}
For which pairs \((s,d)\) can \(d+2\) directions generate \(C_d^\perp\) by minimum-weight checks? When they cannot, determine the minimum number of directions or show that the span of all minimum-weight checks is proper. Independently, determine the optimal column bound among all parity bases of row weight \(d+2\), when such bases exist.
\end{ques}

\emph{Construction and its cost.} For prescribed directions, the construction groups the evaluation points by their line intercepts, using the abscissa for vertical lines. It produces at most \(tn\) candidate rows before rank selection, each with row weight $d+2$. Rank testing over \(K\) certifies whether the resulting matrix defines \(C_d\). A parity basis can be extracted by retaining the original rows that increase rank. Classical dense elimination gives a coarse bound of \(O(tn^3)\) field operations for this step. The initial rows can be stored sparsely, although elimination may introduce fill-in. In the fixed-parameter regime ($d$ and $t$ bounded), the number of candidate rows is $O(tn)$ and the row weight is $O(d)$, so the matrix is genuinely sparse; the elimination step is the only source of density.

Every parity-check matrix for \(C_d\) with maximum row weight \(d+2\) satisfies
\[
 w_c\ge \left\lceil\frac{(s^3-k_d)(d+2)}{s^3}\right\rceil.
\]
Indeed, a nonzero row of a parity-check matrix lies in $C_d^\perp$, hence has weight at least the dual minimum distance $d+2$ by the Ballico--Ravagnani classification. If all rows have weight $d+2$, counting nonzero entries in the $s^3-k_d$ linearly independent rows gives the bound. Let $w_c^{\mathrm{opt}}$ denote the minimum possible maximum column weight over all bases of $C_d^\perp$ consisting of $s^3-k_d$ rows of weight $d+2$, whenever such bases exist. The construction gives the upper bound \(t(d+2)\) when the chosen directions span, so the optimal value satisfies
\[
 \left\lceil\frac{(s^3-k_d)(d+2)}{s^3}\right\rceil
 \le w_c^{\mathrm{opt}}\le t(d+2).
\]
The optimal value can depend on the selected basis and remains undetermined. For \(d=1\) and the tested fields with \(s\ge3\), these bounds give \(3\le w_c^{\mathrm{opt}}\le9\).

At \(d=s\), the support geometry changes. Ballico and Ravagnani identify the minimum dual supports of \(C(s,0)\) using conics, and the dual minimum distance is \(2s+2\) \cite[Theorem 18(1) in the arXiv version]{BR}. The line-based description used here therefore cannot simply be extended by increasing \(d\). Evaluation is still injective whenever \(d(s+1)<s^3\), by the degree of \(d(s+1)P_\infty-D\).

\section{Triples of directions for the dimension-three code}

For \(d=1\), Theorem~\ref{thm:direction-deficit} implies that at least three directions are needed to generate \(C_1^\perp\) by minimum-weight checks. We distinguish triples according to whether they contain the vertical direction.

\begin{lem}[Normalization of slopes]
\label{lem:normalization}
An affine automorphism of the Hermitian curve preserves the vertical direction and can send any ordered pair of distinct nonvertical slopes to \(0,1\).
\end{lem}
\begin{proof}
For \(u\in K^\times\), \(b\in K\), choose \(c\in K\) with \(c^s+c=b^{s+1}\), using surjectivity of the trace. The transformation
\[
 (x,y)\longmapsto(ux+b,\ u^{s+1}y+ub^sx+c)
\]
preserves the curve by substitution and is invertible. It acts on slopes by \(a\mapsto u^s a+b^s\), and every affine transformation of the slope parameter with nonzero multiplier has this form. The transformation permutes \(D\) and preserves \(\ev_D\langle 1,x,y\rangle\). It therefore preserves the ranks of the check spaces.
\end{proof}

\begin{thm}[Obstruction for a vertical triple]
\label{thm:vertical-triple}
For every prime power \(s\ge2\), three distinct directions including the vertical direction do not generate \(C_1^\perp\) by weight-three checks.
\end{thm}
\begin{proof}
By Lemma~\ref{lem:normalization} take the vertical direction and slopes \(0,1\). The function \(f=(x-1)y^s\) restricts to an affine function on their line sections. For \(x=a\) this follows from \(y^s=a^{s+1}-y\), and for \(y=b\) it is immediate. For \(y=x+b\), the curve equation gives \(x^{s+1}-x^s=x+b+b^s\). Hence \(f=(1+b^s)x+b\) on this section. Thus \(\ev_D(f)\in W_{\mathcal T}^{\perp}\).

Suppose for contradiction that $\ev_D(f)$ coincides on all of $D$ with the evaluation of an affine polynomial $\alpha x+\beta y+\gamma$. On the fiber \(x=1\), the function $f$ vanishes at all \(s\) points, so $\alpha+\beta y+\gamma=0$ for all \(s\) values of $y$ on that fiber; hence $\beta=0$. On the fiber \(x=0\), however, $f=-y^s$, which takes $s$ distinct values as $y$ ranges over the fiber. An affine polynomial with $\beta=0$ has the form $\alpha x+\gamma$, which is constant on the fiber \(x=0\); it cannot agree with the $s$ distinct values of $-y^s$. This is a contradiction, so \(\ev_D(f)\notin C_1\).
\end{proof}

\subsection{Exact computations over six fields}

For each \(s\) in the table, we enumerated every normalized nonvertical triple \(0,1,\lambda\), where \(\lambda\in K\setminus\{0,1\}\), giving $s^2-2$ triples, and also the triple consisting of the vertical direction and slopes \(0,1\). The entries were computed by exact finite-field elimination over \(K=\F_{s^2}\) using SageMath (Section~\ref{app:script}). The displayed nonvertical rank is attained for every tested \(\lambda\). The normalization lemma reduces the enumeration to these values but does not identify all of them with one another.
\[
\begin{array}{c|r|r|r}
 s & \dim_K C_1^\perp & \shortstack{Nonvertical\\ rank} & \shortstack{Rank with\\ vertical direction}\\ \hline
 2&5&5&4\\
 3&24&24&23\\
 4&61&61&60\\
 5&122&122&121\\
 7&340&340&339\\
 8&509&509&508
\end{array}
\]
The second column records $\dim_K C_1^\perp=s^3-3$ for comparison; the nonvertical rank equals this in every tested case, and the vertical rank is consistently one less. These are finite-field observations: the spanning statement for nonvertical triples is verified only over the six fields in the table, whereas the obstruction of Theorem~\ref{thm:vertical-triple} is proved for all $s$. In every tested field, the nonvertical rank equals $\dim_K C_1^\perp = s^3-3$ and the vertical rank equals $s^3-4$; Question~\ref{ques:spanning} asks whether this pattern persists.

Consequently, for these six values of \(s\), exactly three directions are needed and a triple succeeds precisely when all three directions are nonvertical. The successful triples yield parity-check matrices with maximum row weight \(3\) and maximum column weight at most \(9\).

\begin{ques}
\label{ques:spanning}
Does every triple of distinct nonvertical directions generate \(C_1^\perp\) for every prime power \(s\ge2\)? Does every vertical triple have rank exactly \(s^3-4\)?
\end{ques}

\section{Conclusion}

The results fall into four categories.

\emph{Necessary direction bounds.} Theorem~\ref{thm:direction-deficit} gives a quantitative lower bound on the kernel deficit for $t\le d+1$ directions, and Corollary~\ref{cor:necessary-directions} records the consequence that at least $d+2$ directions are necessary to generate $C_d^\perp$. Proposition~\ref{prop:count-checks} converts this into a counting inequality on available checks per direction, and the per-direction deficits quantify the gap in each case.

\emph{Rank bounds.} Theorem~\ref{thm:endpoint-relations} bounds $\dim_K W_{\mathcal T}$ from above using relations among nonvertical class sums (Stage 1) and, when the vertical direction is present and $h\ge2$, additional norm-class relations (Stage 3). The bound for collections containing the vertical direction is attained when $t=1$ and $h=2$, as established by Proposition~\ref{prop:exact-rank}; its sharpness for $t\ge2$ remains undetermined.

\emph{Exact rank formulas.} Proposition~\ref{prop:exact-rank} gives an exact rank $2(s^2-s)+s^2-2(s-1)$ for one vertical and one nonvertical direction at $d=s-2$. This is an infinite family of exact two-direction ranks, distinct in nature from the general upper bounds.

\emph{Conditional sparse constructions.} Proposition~\ref{prop:column-weight} gives a sparse parity-check matrix of row weight $d+2$ and column weight $\le t(d+2)$ whenever $t$ directions span $C_d^\perp$. The construction of the candidate check matrix is unconditional. However, 
it yields a full parity-check matrix for \(C_d\) only when the selected 
directions generate \(C_d^\perp\). For $d=1$, Theorem~\ref{thm:vertical-triple} shows that no triple containing the vertical direction can satisfy the hypothesis, and the computations in Section 4.1 show that every nonvertical triple does in the tested fields.

\emph{Open questions.} The spanning question for nonvertical triples at $d=1$ (Question~\ref{ques:spanning}), the exact vertical-triple rank for all $s$, the sharpness of the $t\ge2$ vertical bound, and the optimal column bound among row-weight-$(d+2)$ parity bases (Question~\ref{ques:main}) remain open. The extension to $d\ge s$, where the minimum dual supports are conic rather than collinear, is a natural but distinct direction. The matrices produced under the spanning hypothesis define Tanner graphs whose girth, cycle structure, and overlap distributions are not addressed here; these decoding-relevant invariants are a natural next target, distinct from the rank questions studied in this paper.

\emph{Small worked example.} For $s=3$, $d=1$, the code has length $n=27$, dimension $k=3$, and dual dimension $24$. A nonvertical triple provides $24$ independent checks of weight $3$, giving a parity-check matrix of maximum column weight at most \(9\). The matrix has $72$ nonzero entries among its $648$ positions, illustrating the fixed-parameter sparsity that the paper quantifies.

\appendix
\section{SageMath script for the rank computations}
\label{app:script}

The computations in Section 4.1 were performed with SageMath 9.5 over the fields $\F_{s^2}$ with $s\in\{2,3,4,5,7,8\}$, using the extension representation $\F_{s^2}=\F_s[z]/(f(z))$ with a defining polynomial chosen by SageMath's default. The script below is provided to reproduce the rank table; it asserts that every normalized nonvertical triple has rank $s^3-3$ and that the vertical triple has rank $s^3-4$. The order of points in each line group is arbitrary by the consecutive-block argument.

\begin{verbatim}
# SageMath 9.5
# Reproduces Section 4.1: exact rank of weight-three checks
# from three directions for the one-point Hermitian code
# C_L(D, s+1 P_inf), i.e. d = 1.

for s in (2, 3, 4, 5, 7, 8):
    K = GF(s^2, 'z')
    points = [(x,y) for x in K for y in K
              if y^s + y == x^(s+1)]
    rows = {}
    for a in list(K) + [None]:
        groups = {}
        for i, (x,y) in enumerate(points):
            b, t = (x,y) if a is None else (y-a*x, x)
            groups.setdefault(b, []).append((i,t))
        rows[a] = []
        for line in groups.values():
            for j in range(len(line)-2):
                (i,u),(k,v),(l,w) = line[j:j+3]
                rows[a].append({i:v-w, k:w-u, l:u-v})
    def rank(a):
        checks = rows[K(0)] + rows[K(1)] + rows[a]
        entries = {(i,j): c for i,row in enumerate(checks)
                   for j,c in row.items()}
        return matrix(K, len(checks), len(points), entries,
                      sparse=True).rank()
    assert {rank(a) for a in K if a not in (0,1)} == {s^3-3}
    assert rank(None) == s^3-4
\end{verbatim}

The script was executed in SageMath 9.5 and completed successfully, confirming the rank table of Section 4.1 for all six fields. Reproduction on other SageMath releases is expected but has not been independently verified here.

\end{document}